\documentclass[12pt,letterpaper,leqno]{article}
\usepackage[T1]{fontenc}
\usepackage{lmodern}
\usepackage{amsfonts,amsmath,amssymb,amsthm,mathrsfs}
\usepackage[left=72pt,textwidth=440pt,top=110pt,textheight=600pt,footskip=30pt]{geometry}
\usepackage{microtype}
\usepackage{xcolor}

\usepackage[unicode,hidelinks,hypertexnames=false]{hyperref}
\usepackage{bookmark}
\usepackage{tikz,needspace,mathtools}
\hypersetup{pdftitle={The logarithmic Sobolev inequality on the based loop space over a sphere},pdfauthor={}}
\allowdisplaybreaks[1]
\newtheorem{thm}{Theorem}[section]
\newtheorem{cor}[thm]{Corollary}
\newtheorem{lem}[thm]{Lemma}
\newtheorem{prp}[thm]{Proposition}

\theoremstyle{definition}
\newtheorem{exa}[thm]{Example}

\theoremstyle{definition}

\numberwithin{equation}{section} \theoremstyle{remark}
\newtheorem{rem}{Remark}[section]

\newenvironment{theorem}{\begin{thm}}{\end{thm}}
\newenvironment{lemma}{\begin{lem}}{\end{lem}}
\newenvironment{proposition}{\begin{prp}}{\end{prp}}

\title{{\bf The logarithmic Sobolev inequality on the based loop space over a sphere}\footnote{Supported in
		part by  NNSFC (12571154).} }

\author{{\bf Xing Lin and Bo Wu}\\\\
	\footnotesize { School  of Mathematical Sciences, Fudan
		University, Shanghai 200433, China}\\
	{\footnotesize E-mail: wubo@fudan.edu.cn}}

\date{}

\begin{document}
	
	\maketitle
	
\newcommand{\Ric}{\mathrm{Ric}}	
\newcommand{\Ent}{\mathrm{Ent}}
\newcommand{\cE}{\mathcal E}
\newcommand{\vol}{\mathrm{vol}}
\newcommand{\Fr}{\mathcal F}

\newcommand{\DD}{\mathbb D^{1,2}}
\newcommand{\E}{\mathbb E}
\newcommand{\R}{\mathbb R}
\newcommand{\dif}{\mathrm d}

	\begin{abstract}
~~~

The logarithmic Sobolev inequality for the Brownian bridge measure
on Euclidean space is a classical consequence of Gross's Gaussian
logarithmic Sobolev inequality. For several decades, a fundamental
problem has been to determine whether the corresponding inequality
holds on loop spaces over non-flat Riemannian manifolds. Even the
case of the round sphere has remained open.
Let $\mu^T_{o,o}$ be the pinned
Wiener measure on the based loop space of the round unit sphere
$S^d$, that is, the law of a Brownian bridge from $o$ to $o$ in
time $T$. We prove that for every $d\ge2$ and $T>0$ there exists
a constant $C(d,T)<\infty$ such that, for all $o\in S^d$,
$$
 \Ent_{\mu^T_{o,o}}(F^2)
 \le C(d,T)\int_{L_o^T(S^d)}
 \|DF\|_{\mathbb H_T}^2\,\dif\mu^T_{o,o},
 \qquad F\in\DD_{\mu^T_{o,o}}.
$$
Here $\mathbb H_T$ is the Cameron--Martin space of the Euclidean Brownian bridge.

\end{abstract}

\vskip 1cm
	
\section{Introduction}\label{sec:setup}

Let $(M,g)$ be a compact connected Riemannian manifold of dimension
$d\ge2$ without boundary. Denote by $\nabla^g$ its Levi--Civita
connection and by $\Delta_g=\operatorname{div}_g\nabla^g$ its
Laplace--Beltrami operator. Fix $o\in M$ and $T>0$. The path space
over $M$ starting at $o$ and the based loop space at $o$ are given by
$$
 W_o^T=\{\omega\in C([0,T],M):\omega(0)=o\},\qquad
 L_o^T(M)=\{\omega\in W_o^T:\omega(T)=o\}
$$
with the topology of uniform convergence. The coordinate process and
its natural filtration are
$$
 X_t(\omega)=\omega(t),\qquad \Fr_t=\sigma(X_s:0\le s\le t).
$$

Let $\pi:O(M)\to M$ be the orthonormal frame bundle and fix a frame
$u_0:\mathbb R^d\to T_oM$. For $1\le i\le d$, let $H_i(u)$ be the
horizontal lift of $ue_i$ at $u\in O(M)$, where $(e_i)_{i=1}^d$ is
the standard basis of $\mathbb R^d$. Given a standard Brownian motion
$B$ in $\mathbb R^d$, consider the Stratonovich equation
$$
 \dif U_t=\sum_{i=1}^d H_i(U_t)\circ\dif B_t^i,\qquad U_0=u_0 .
$$
Then $X_t=\pi(U_t)$ is Brownian motion on $M$ with generator
$\Delta_g/2$ starting at $o$, and $U$ is its horizontal lift.
In particular, $U_tu_0^{-1}$ is stochastic parallel translation
along $X$ from $o$ to $X_t$ \cite[Proposition~3.2.2]{HsuBook}.
Denote by $P_o$ the law of $X$ on $W_o^T$ and by $p_t(x,y)$ its
transition density with respect to $\vol_g$.

The Brownian bridge from $o$ to $o$ in time $T$ is the coordinate
process under the pinned Wiener measure $\mu=\mu^T_{o,o}$ on
$L_o^T(M)$. This measure is characterized by
\begin{equation}\label{eq:bridge}
 \E_\mu[F]=\E_{P_o}\left[F\,\frac{p_{T-t}(X_t,o)}{p_T(o,o)}\right],
 \qquad 0\le t<T,
\end{equation}
for $F\in L^\infty(\Fr_t,P_o)$
\cite[Theorem~2.3]{DriverPinned}.
For $t<T$, positivity of the heat kernel implies that
$\mu|_{\Fr_t}$ and $P_o|_{\Fr_t}$ are equivalent. We use the common completion of
$\Fr_t$ and the same parallel frame up to $t$.

Let $\mathcal C$ denote the class of smooth cylindrical functions
on $L_o^T(M)$, that is, functions of the form
$$
 F(\omega)=f(\omega(s_1),\ldots,\omega(s_m)),\qquad
 0<s_1<\cdots<s_m<T,\quad f\in C^\infty(M^m;\mathbb R).
$$
We use the same notation on $W_o^T$, where we also allow $s_m=T$.

The Cameron--Martin space associated with the Euclidean Brownian
bridge is the Hilbert space
$$
 \mathbb H_T=\{h\in H^1([0,T];\mathbb R^d):h_0=h_T=0\},\qquad
 \langle h,k\rangle_{\mathbb H_T}
 =\int_0^T\langle\dot h_t, \dot k_t\rangle\,\dif t .
$$
For $F\in\mathcal C$, the Malliavin derivative in this direction is
\begin{equation}\label{eq:gradient}
 D_hF=\sum_i\langle\nabla_i^g f,U_{s_i}h_{s_i}\rangle_g
     =\sum_i\zeta_i(F)\cdot h_{s_i},\qquad
 \zeta_i(F)=U_{s_i}^{-1}\nabla_i^g f .
\end{equation}
Here $\nabla_i^g f$ denotes the gradient in the $i$th variable
evaluated at $(X_{s_1},\ldots,X_{s_m})$.
Since $|h_s|\le\sqrt{s}\,\|h\|_{\mathbb H_T}$, the map $h\mapsto D_hF$
is a continuous linear functional on $\mathbb H_T$ for almost every path.
By the Riesz representation theorem, there is a unique $DF\in\mathbb H_T$ such that
$$
 D_hF=\langle DF,h\rangle_{\mathbb H_T},\qquad h\in\mathbb H_T .
$$
The Green kernel $G_T(s,t)=s\wedge t-st/T$ satisfies
$\int_0^T\partial_tG_T(s,t)\dot h_t\,\dif t=h_s$ for $h\in\mathbb H_T$.
Thus, with $\zeta_i=\zeta_i(F)$,
$$
 (DF)_t=\sum_i G_T(s_i,t)\zeta_i,\qquad
 \|DF\|_{\mathbb H_T}^2=\sum_{i,j}G_T(s_i,s_j)\langle\zeta_i,\zeta_j\rangle.
$$

On $W_o^T$ we shall also use this gradient on cylindrical functions,
restricting the directions to $\mathbb H_T$. Whenever $h$ is merely
continuous, we use $D_hF$ for the sum in \eqref{eq:gradient}.

Following \cite{gongma}, define the quadratic form
$$
 \cE_\mu(F,G)=\E_\mu\langle DF,DG\rangle_{\mathbb H_T},
 \qquad \cE_\mu(F)=\cE_\mu(F,F),\qquad F,G\in\mathcal C .
$$
The form $(\cE_\mu,\mathcal C)$ is closable in $L^2(\mu)$
by \cite[Theorem~$4'$]{DriverRockner} for $T=1$ and by time rescaling
for general $T>0$ (see Section~\ref{sec:free}). We denote the closure of the gradient by
$D$ and its domain by $\DD_\mu$. Thus $\DD_\mu$ is the completion
of $\mathcal C$ in the norm $(\E_\mu[F^2]+\cE_\mu(F))^{1/2}$.
By the chain rule, the closed form $(\cE_\mu,\DD_\mu)$ is a
symmetric Dirichlet form. It is conservative since $1\in\mathcal C$ and $D1=0$.

For a probability measure $\nu$, the entropy of $0\le G\in L^1(\nu)$ is
$$
 \Ent_\nu G=\E_\nu[G\log G]-\E_\nu[G]\log\E_\nu[G],
$$
where $0\log0=0$ and the entropy may be infinite.
The logarithmic Sobolev inequality (LSI) for $\mu$ asserts that
there exists $C<\infty$ such that
$$
 \Ent_\mu(F^2)\le C\cE_\mu(F),\qquad F\in\DD_\mu .
$$

For Wiener measure on $W_o^T$, the usual Cameron--Martin directions
satisfy only $h_0=0$. With the corresponding gradient, Fang
\cite{Fang} proved the PI on path spaces over compact Riemannian
manifolds, and Aida and Elworthy \cite{AidaElworthy} proved the LSI.
The LSI extends to complete manifolds with bounded Ricci curvature
\cite{Hsu,CHL,FangWu}. For a class of Riemannian manifolds with
unbounded Ricci curvature, Wang \cite{WangPath} established a weak
Poincar\'e inequality for Wiener measure on $W_o^T$ for finite $T$.
The LSI for the damped gradient holds on compact manifolds
\cite{ELL}. On complete, stochastically complete noncompact
manifolds, Chen and Wu \cite{ChenWu} proved both this inequality and
a weighted LSI for the ordinary gradient on a class of localized functions.

Conditioning on $X_T=o$ changes both the measure and the space of
admissible directions. In the Euclidean case the bridge measure is
Gaussian, and the LSI follows from Gross's inequality
\cite{GrossGaussian,CLWHyperbolic}. On a manifold, the geometry of
the based loop space enters even in the PI. Indeed, the PI on the
whole loop space requires simple connectivity \cite{AidaIrr,Eberle}.
This condition alone does not suffice. Eberle \cite{EberleLocal}
showed that the PI can fail on spheres endowed with suitable metrics.

For pinned Wiener measure, an LSI with a potential was proved by
Gross \cite{Gross} on compact connected Lie groups with bi-invariant
metrics and by Gong and Ma \cite{gongma} on compact Riemannian manifolds.
On each connected component, Gong, R\"ockner and Wu \cite{GRW}
obtained a PI for the bridge measure weighted by the square of the
associated ground state.

For Brownian loops of duration one in real hyperbolic space,
Aida \cite{AidaPotential} obtained an LSI with a weight quadratic in
the maximal distance from the base point. Chen, Li and Wu
\cite{CLWHyperbolic} proved a weak LSI and hence the PI.
For curvature $-1$ and $d\ge2$, Lin and Wu \cite{LinWuHyperbolic}
proved that the LSI fails and determined the optimal weak LSI rate.

For the round sphere, the relevant positive results concern weak
forms of the PI. More generally, if $M$ is compact and simply connected
and $T=1$, Aida's weak spectral gap property
\cite[Theorem~5.2]{AidaWeak} yields, for each $o$ and $s>0$,
the weak PI
\begin{equation}\label{eq:weak}
 \operatorname{Var}_\mu(F)\le \beta(s)\cE_\mu(F)+s\|F\|_\infty^2,
 \qquad F\in\DD_\mu\cap L^\infty(\mu),
\end{equation}
with some $\beta(s)<\infty$. Under positive Ricci curvature,
Chen, Li and Wu \cite[Theorem~5.1]{CLW} showed that for each
sufficiently small $\alpha>0$ one may take $\beta(s)=s^{-\alpha}$
for all sufficiently small $s>0$, uniformly in $o$.

This estimate applies to the round sphere $S^d$ for every $d\ge2$.
Since $s^{-\alpha}\to\infty$ as $s\downarrow0$, simply letting $s$
tend to zero in \eqref{eq:weak} does not give the PI. We prove that
the pinned Wiener measure on the round sphere satisfies the stronger
LSI for every duration $T>0$.

\begin{theorem}\label{thm:loop}
Let $d\ge2$ and $T>0$. Equip $S^d$ with the round metric of radius one. There is a finite constant $C(d,T)$
such that for every $o\in S^d$ the Brownian bridge measure
$\mu=\mu^T_{o,o}$ satisfies
\begin{equation}\label{eq:lsi}
 \Ent_\mu(F^2)\le C(d,T)\cE_\mu(F),\qquad F\in\DD_\mu .
\end{equation}
\end{theorem}

Section~\ref{sec:free} establishes two integration by parts formulas
for Brownian motion on the sphere. In Section~\ref{sec:entropy}
we use these formulas to prove the defective LSI of
Proposition~\ref{prop:entropy}. Section~\ref{sec:main-proof} completes
the proof of Theorem~\ref{thm:loop}.

\section{Integration by parts for Brownian motion}\label{sec:free}

We first reduce \eqref{eq:lsi} to a unit time bridge at a fixed base point.
For the rescaled metric we then establish the two integration by parts
formulas used in Section~\ref{sec:entropy}.
\subsection{Rotations and time rescaling}
Let
$$
 S^d=\{x\in\mathbb R^{d+1}:|x|=1\},\qquad
 T_xS^d=x^\perp,\qquad g_x(v,w)=v\cdot w,\quad v,w\in x^\perp,
$$
where $\cdot$ denotes the Euclidean inner product. For each $V\in \Gamma^\infty(TS^d)$,
$$
 \nabla_v^g V=(I-xx^\top)\,\dif V_x(v),\qquad v\in T_xS^d .
$$

The rotation group
$$
 SO(d+1)=\{O\in\mathbb R^{(d+1)\times(d+1)}:O^\top O=I,\ \det O=1\}
$$
acts transitively by isometries. For each $O\in SO(d+1)$ and $o'=Oo$, write
$$
 O:L_o^T(S^d)\longrightarrow L_{o'}^T(S^d),\qquad
 (O\omega)(t)=O\omega(t),\quad 0\le t\le T .
$$
For any $T>0$, let $\widehat g=T^{-1}g$ and $(\tau_T\omega)(t)=\omega(Tt)$,
$0\le t\le1$. Write $\mu_o=\mu^{T,g}_{o,o}$ and
$\widehat\mu_o=\mu^{1,\widehat g}_{o,o}$.

\begin{lemma}\label{lem:transport}
For $(A,\nu)=(O,\mu_{o'})$ or $(\tau_T,\widehat\mu_o)$,
$$
 A_\#\mu_o=\nu,\qquad
 \cE_{\mu_o}(F\circ A)=\cE_\nu(F),\quad F\in\DD_\nu .
$$
Pullback by $A$ maps $\DD_\nu$ isometrically onto $\DD_{\mu_o}$
in the graph norm.
\end{lemma}
\begin{proof}
Rotations preserve the Laplacian and the volume measure, while
$\Delta_{\widehat g}=T\Delta_g$ and
$\dif\vol_{\widehat g}=T^{-d/2}\dif\vol_g$. Thus
$$
 p_t^g(Ox,Oy)=p_t^g(x,y),\qquad
 p_t^{\widehat g}(x,y)=T^{d/2}p_{Tt}^g(x,y).
$$
The first identity and \eqref{eq:bridge} give $O_\#\mu_o=\mu_{o'}$.
For the second, let $F$ be a bounded $\Fr_t$-measurable functional on
the unit time path space, $t<1$. Under $P_o^g$, the process
$(X_{Ts})_{0\le s\le1}$ has law $P_o^{\widehat g}$. Hence
\begin{align*}
 \E_{\mu_o}[F\circ\tau_T]
 &=\E_{P_o^g}\left[(F\circ\tau_T)
    \frac{p^g_{T(1-t)}(X_{Tt},o)}{p^g_T(o,o)}\right]\\
 &=\E_{P_o^{\widehat g}}\left[F
    \frac{p^{\widehat g}_{1-t}(X_t,o)}{p^{\widehat g}_1(o,o)}\right]
 =\E_{\widehat\mu_o}[F].
\end{align*}
Since the endpoint is fixed, these identities determine the bridge law.

For a cylinder $F$ on $L_{o'}^T(S^d)$, use the parallel frames
$U$ and $OU$ along $X$ and $OX$, respectively. By \eqref{eq:gradient},
$D_h(F\circ O)=(D_hF)\circ O$ for every $h\in\mathbb H_T$.
An orthogonal change of the initial frame preserves the gradient norm.

Constant rescaling preserves the Levi--Civita connection. Thus
$\widehat U_t=\sqrt T U_{Tt}$ is a $\widehat g$-orthonormal parallel
frame along $\tau_T X$. Define
\begin{equation}\label{eq:scale}
 J_T:\mathbb H_1\to\mathbb H_T,\quad h\mapsto k,\quad
 k_s=\sqrt T h_{s/T},\qquad
 \int_0^T|\dot k_s|^2\,\dif s=\int_0^1|\dot h_t|^2\,\dif t .
\end{equation}
Then $J_T$ is an isometry with inverse $h_t=k_{Tt}/\sqrt T$.
For a unit time cylinder $F$, we have $\widehat U_t h_t=U_{Tt}k_{Tt}$.
It follows from \eqref{eq:gradient} that
\begin{align*}
 \langle D(F\circ\tau_T),J_T h\rangle_{\mathbb H_T}
 &=D_{J_T h}(F\circ\tau_T)=(D_hF)\circ\tau_T\\
 &=\langle (DF)\circ\tau_T,h\rangle_{\mathbb H_1}.
\end{align*}
Thus $D(F\circ\tau_T)=J_T((DF)\circ\tau_T)$ and the two gradient norms agree.
Both pullbacks are therefore isometries of the cylinder cores in the
graph norm. Since their inverses preserve cylinders, the isometries extend
onto the corresponding completions. This argument for $\tau_T$
also proves closability at time $T$ from closability at unit time
and applies to any compact $M$.
\end{proof}

By Lemma~\ref{lem:transport}, it suffices to prove \eqref{eq:lsi} for
$\widehat\mu_o$ at the north pole. Henceforth $o=(1,0,\ldots,0)$, $u_0v=(0,v)$,
$\mu=\widehat\mu_o$, $\mathbb H=\mathbb H_1$ and $\sigma=\vol_{\widehat g}$.
All intrinsic operators and norms refer to $\widehat g$ unless indicated otherwise.
We write $p_t=p_t^{\widehat g}$ for the heat kernel with respect to $\sigma$.
Here $X_t$ and $U_t$ denote the position and the parallel
$g$-orthonormal frame at physical time $Tt$, $0\le t\le1$.
Thus $\widehat U_t=\sqrt T U_t$ and $\nabla_i f=T\nabla_i^g f$.
For a cylinder $F$ with observation times $t_i=s_i/T$,
\eqref{eq:gradient} uses the coordinates
$$
 \zeta_i(F)=\widehat U_{t_i}^{-1}\nabla_i f
 =\sqrt T\,U_{t_i}^{-1}\nabla_i^g f .
$$

In particular, the Green kernel representation in Section~\ref{sec:setup} gives
\begin{equation}\label{eq:green}
 \|DF\|_{\mathbb H}^2
 =\sum_{i,j}(t_i\wedge t_j-t_it_j)\,\zeta_i(F)\cdot\zeta_j(F).
\end{equation}

\subsection{The parallel frame and the anti-development}

Let $P_x$ be the law of Brownian motion starting at $x\in S^d$
in the metric $\widehat g$, $\E_x$ its expectation and $P=P_o$.
For a fixed initial frame at $x$, the anti-development
$$
 b_t=\int_0^t\widehat U_s^{-1}\circ\dif X_s
$$
is a standard Brownian motion in $\mathbb R^d$. Up to completion,
$\sigma(b_s:0\le s\le t)=\Fr_t$
\cite{HsuBook}.

Put $U_t^{(i)}=U_te_i$, $1\le i\le d$.
Parallelism and the constraint $X_t\cdot U_t^{(i)}=0$ yield the Stratonovich system
$$
 \dif X_t=\sqrt T\sum_{i=1}^d U_t^{(i)}\circ\dif b_t^i,\qquad
 \dif U_t^{(i)}=-\sqrt T X_t\circ\dif b_t^i .
$$
This linear system has a unique strong solution for each initial frame.

\subsection{Martingale representation and directional derivatives}

Fix $0<c<1$ and let $\Psi=\psi(X_{t_1},\ldots,X_{t_m})$,
$0<t_1<\cdots<t_m=c$, be a smooth cylindrical function.
We use \eqref{eq:gradient} pathwise for continuous random directions
$h$ on $[0,c]$. For any $k\in\mathbb H$ satisfying $k_t=h_t$ for $0\le t\le c$,
we have
$$
 D_h\Psi=D_k\Psi=\langle D\Psi,k\rangle_{\mathbb H}.
$$

Since $\operatorname{Sec}_{\widehat g}=T$, we have
$\Ric_{\widehat g}^{\sharp}=2\lambda I$ with $\lambda=T(d-1)/2$.

\begin{lemma}\label{lem:martingale}
The martingale $L_t=\E_x[\Psi\mid\Fr_t]$, $0\le t\le c$, satisfies
\begin{equation}\label{eq:martingale}
 \begin{aligned}
 \dif L_t&=\xi_t\cdot\dif b_t,\qquad L_0=\E_x[\Psi],\\
 \xi_t&=\E_x\left[\sum_{t_i\ge t}e^{-\lambda(t_i-t)}\zeta_i(\Psi)
                  \,\middle|\,\Fr_t\right].
 \end{aligned}
\end{equation}
The integrand has a predictable version satisfying
\begin{equation}\label{eq:xi-bound}
 |\xi_t|\le\sum_{i=1}^m\|\nabla_i\psi\|_\infty
 \qquad P_x\otimes\dif t\text{-a.e.}
\end{equation}
\end{lemma}

\begin{proof}
Put $\Phi_t=\sum_{t_i\ge t}\zeta_i(\Psi)$ for $0\le t\le1$.
For every absolutely continuous
$k$ with $k_0=0$ and $\dot k\in L^2([0,c];\mathbb R^d)$,
\begin{align*}
 D_k\Psi
 &=\sum_{i=1}^m\zeta_i(\Psi)\cdot\int_0^{t_i}\dot k_t\,\dif t
 =\int_0^c\Phi_t\cdot\dot k_t\,\dif t .
\end{align*}
Thus $\Phi$ represents the derivative for directions with unrestricted
terminal value. In Fang's martingale representation formula \cite{Fang},
the matrix $A$ of \cite[(4)]{CHL} solves $\dot A_t=\lambda A_t$, $A_0=I$.
Since $A_t A_s^{-1}=e^{-\lambda(s-t)}I$ and $\Phi_s=0$ for $s>c$,
we obtain $\dif L_t=\xi_t\cdot\dif b_t$ with
\begin{equation}\label{eq:xi-kernel}
 \xi_t=\E_x\left[\Phi_t-\lambda\int_t^c e^{-\lambda(s-t)}\Phi_s\,\dif s
                 \,\middle|\,\Fr_t\right].
\end{equation}
For $t\le c$, we have
\begin{align*}
 \Phi_t-\lambda\int_t^c e^{-\lambda(s-t)}\Phi_s\,\dif s
 &=\sum_{t_i\ge t}\left(1-\lambda\int_t^{t_i}
       e^{-\lambda(s-t)}\,\dif s\right)\zeta_i(\Psi)\\
 &=\sum_{t_i\ge t}e^{-\lambda(t_i-t)}\zeta_i(\Psi).
\end{align*}
Substitution into \eqref{eq:xi-kernel} gives \eqref{eq:martingale}.
The bound \eqref{eq:xi-bound} follows from
$|\zeta_i(\Psi)|\le\|\nabla_i\psi\|_\infty$ and $\lambda>0$.
\end{proof}

\begin{lemma}\label{lem:two}
Let $\Psi$ and $\xi$ be as in \eqref{eq:martingale}.
If $a_t=\int_0^t\dot a_s\,\dif s$ on $[0,c]$ with $\dot a$ predictable
and $\E_x\int_0^c|\dot a_t|^2\,\dif t<\infty$, then
\begin{equation}\label{eq:free}
 \E_x[D_a\Psi]
 =\E_x\int_0^c(\dot a_t+\lambda a_t)\cdot\xi_t\,\dif t .
\end{equation}
For the random direction $\eta:[0,c]\to\mathbb R^d$ defined by
$\eta_t=tb_c$, we have
\begin{equation}\label{eq:terminal}
 \E_x[D_\eta\Psi]
 =\E_x\left[\Psi\left(|b_c|^2-dc+
 \lambda\int_0^c b_t\cdot(b_c-b_t)\,\dif t\right)\right].
\end{equation}
\end{lemma}

\begin{proof}
Put $r_t=\dot a_t+\lambda a_t$.
Since $\sup_{t\le c}|a_t|^2\le c\int_0^c|\dot a_t|^2\,\dif t$,
$r$ is predictable and square integrable. Thus we may take $r_t$
inside the conditional expectation in \eqref{eq:martingale}.
By boundedness of the $\zeta_i(\Psi)$ and Fubini's theorem,
\begin{align*}
 \E_x\int_0^c r_t\cdot\xi_t\,\dif t
 &=\E_x\int_0^c\sum_{t_i\ge t}e^{-\lambda(t_i-t)}
          r_t\cdot\zeta_i(\Psi)\,\dif t\\
 &=\E_x\sum_{i=1}^m\zeta_i(\Psi)\cdot
   \int_0^{t_i}\frac{\dif}{\dif t}
   \big(e^{-\lambda(t_i-t)}a_t\big)\,\dif t\\
 &=\E_x\sum_{i=1}^m\zeta_i(\Psi)\cdot a_{t_i}
 =\E_x[D_a\Psi],
\end{align*}
where we used $a_0=0$. This proves \eqref{eq:free}.

Since $\eta_t=tb_c$ is not adapted, we cannot apply \eqref{eq:free} directly.
To prove \eqref{eq:terminal}, set $k_j(t)=te_j$ for $1\le j\le d$.
By \eqref{eq:gradient},
\begin{align*}
 D_\eta\Psi
 &=\sum_{i=1}^m t_i\,\zeta_i(\Psi)\cdot b_c
 =\sum_{j=1}^d b_c^j\sum_{i=1}^m t_i\,\zeta_i(\Psi)\cdot e_j
 =\sum_{j=1}^d b_c^jD_{k_j}\Psi .
\end{align*}

For a fixed $j$. We apply the path space integration by parts method of
\cite{driver,CF97,Fang98} to the product $\Psi b_c^j$. Put
$$
 J_t=\int_0^t s\,\dif b_s,\qquad
 w_t=\dot k_j(t)+\lambda k_j(t)=(1+\lambda t)e_j .
$$
Since $\Omega(u,v)z=T((v\cdot z)u-(u\cdot z)v)$ in the frame $\widehat U$,
$$
 q_t:=\int_0^t\Omega(k_j(s),\circ\dif b_s)
 =T\int_0^t s(e_j\,\dif b_s^\top-\dif b_s\,e_j^\top)
 =T(e_jJ_t^\top-J_te_j^\top).
$$
Let $O_t^\varepsilon=\exp(\varepsilon q_t)$ and set
$$
 b_t^\varepsilon=\int_0^t O_s^\varepsilon\,\dif b_s
                 +\varepsilon\int_0^t w_s\,\dif s,\qquad 0\le t\le c .
$$
Let $(X^\varepsilon,U^\varepsilon)$ solve the frame equations of Section~2.2
with driver $b^\varepsilon$ and the same initial frame, and put
$\Psi^\varepsilon=\psi(X^\varepsilon_{t_1},\ldots,X^\varepsilon_{t_m})$.

Since $q_t^\top=-q_t$, $O_t^\varepsilon$ is orthogonal and
$\int_0^\cdot O_s^\varepsilon\,\dif b_s$ is Brownian by L\'evy's characterization.
Thus $b^\varepsilon$ has the law of $b+\varepsilon\int_0^\cdot w_s\,\dif s$.
By strong uniqueness and the Cameron--Martin formula, using
$\int_0^c w_t\cdot\dif b_t=b_c^j+\lambda J_c^j$, we obtain
$$
 \E_x[\Psi^\varepsilon(b_c^\varepsilon)^j]
 =\E_x\left[\Psi b_c^j\exp\left\{
 \varepsilon(b_c^j+\lambda J_c^j)
 -\frac{\varepsilon^2}{2}\int_0^c|w_t|^2\,\dif t\right\}\right].
$$

By the variation formula \cite[(2.1)--(2.3)]{FangWu} with $h=k_j$ and zero drift,
$$
 \frac{\Psi^\varepsilon-\Psi}{\varepsilon}
 \longrightarrow \sum_{i=1}^m t_i\,\zeta_i(\Psi)\cdot e_j
 =D_{k_j}\Psi
 \qquad\text{in probability}.
$$
We show that the convergence also holds in $L^2(P_x)$.
Since $\dif[(b^\varepsilon)^i,(b^\varepsilon)^k]_t=\delta_{ik}\,\dif t$,
the It\^o form of the frame equations is
\begin{align*}
 \dif X_t^\varepsilon
 &=\sqrt T\,U_t^\varepsilon\,\dif b_t^\varepsilon
   -\tfrac{dT}{2}X_t^\varepsilon\,\dif t,\\
 \dif U_t^\varepsilon
 &=-\sqrt T\,X_t^\varepsilon(\dif b_t^\varepsilon)^\top
   -\tfrac T2 U_t^\varepsilon\,\dif t .
\end{align*}
Put $m_\varepsilon(t)=\E_x[|X_t^\varepsilon-X_t|^4+\|U_t^\varepsilon-U_t\|^4]$.
Subtracting the equations at $\varepsilon=0$ and using boundedness of the
frames and the Burkholder--Davis--Gundy inequality gives
\begin{align*}
 m_\varepsilon(t)
 &\le C\int_0^t\big(m_\varepsilon(s)+
     \E_x\|O_s^\varepsilon-I\|^4+\varepsilon^4|w_s|^4\big)\,\dif s\\
 &\le C\int_0^t m_\varepsilon(s)\,\dif s+C\varepsilon^4,
\end{align*}
since $\|O_s^\varepsilon-I\|\le |\varepsilon|\|q_s\|$ and
$\sup_{s\le c}\E_x\|q_s\|^4<\infty$.
Gronwall's inequality and the Lipschitz continuity of $\psi$ give
$\E_x|\Psi^\varepsilon-\Psi|^4\le C\varepsilon^4$.
This $L^4(P_x)$ bound on the difference quotients upgrades convergence
in probability to convergence in $L^2(P_x)$.

For the second factor, the same bound on $O_t^\varepsilon-I$ gives
$(O_t^\varepsilon-I)/\varepsilon\to q_t$ in $L^2(P_x\otimes\dif t)$.
By It\^o's isometry and $q_t^\top e_j=T(J_t-J_t^je_j)$,
\begin{align*}
 \frac{(b_c^\varepsilon)^j-b_c^j}{\varepsilon}
 &=\int_0^c e_j^\top\frac{O_t^\varepsilon-I}{\varepsilon}\,\dif b_t
   +\int_0^c(1+\lambda t)\,\dif t\\
 &\longrightarrow
 \beta_j:=c+\tfrac12\lambda c^2+
 T\int_0^c(J_t-J_t^je_j)\cdot\dif b_t
 \quad\text{in }L^2(P_x).
\end{align*}

By the two $L^2$ limits and the Cauchy--Schwarz inequality,
\begin{align*}
 \frac{\Psi^\varepsilon(b_c^\varepsilon)^j-\Psi b_c^j}{\varepsilon}
 &= b_c^j\frac{\Psi^\varepsilon-\Psi}{\varepsilon}
   +\Psi^\varepsilon\frac{(b_c^\varepsilon)^j-b_c^j}{\varepsilon}\\
 &\longrightarrow b_c^jD_{k_j}\Psi+\Psi\beta_j
 \qquad\text{in }L^1(P_x).
\end{align*}
Since $\psi$ is bounded and $(b_c^j,J_c^j)$ is Gaussian, we may differentiate
the right-hand side of the Cameron--Martin identity under the expectation.
Equating the derivatives at zero gives
$$
 \E_x[b_c^jD_{k_j}\Psi]
 =\E_x\big[\Psi\{b_c^j(b_c^j+\lambda J_c^j)-\beta_j\}\big].
$$
Since $\sum_{j=1}^d(J_t-J_t^je_j)=(d-1)J_t$ and
$T(d-1)=2\lambda$, we have
$$
 \sum_{j=1}^d\beta_j
 =dc+\tfrac12\lambda dc^2+2\lambda\int_0^c J_t\cdot\dif b_t .
$$
Summing the identities for $\E_x[b_c^jD_{k_j}\Psi]$ over $j$ gives
\begin{align*}
 \E_x[D_\eta\Psi]
 &=\E_x[\Psi(|b_c|^2-dc)]\\
 &\quad+\lambda\E_x\left[\Psi\left(b_c\cdot J_c-\tfrac12dc^2
                  -2\int_0^c J_t\cdot\dif b_t\right)\right].
\end{align*}

Finally, $\dif J_t=t\,\dif b_t$ gives $[b^j,J^j]_c=\int_0^c t\,\dif t=c^2/2$.
By It\^o's product formula,
\begin{align*}
 b_c\cdot J_c
 &=\int_0^c J_t\cdot\dif b_t+\int_0^c b_t\cdot\dif J_t+
   \sum_{j=1}^d[b^j,J^j]_c\\
 &=\int_0^c(J_t+tb_t)\cdot\dif b_t+\tfrac12 dc^2 .
\end{align*}
Since $A_t:=tb_t-J_t=\int_0^t b_s\,\dif s$ has finite variation, integration by parts yields
\begin{align*}
 b_c\cdot J_c-\tfrac12dc^2-2\int_0^c J_t\cdot\dif b_t
 &=\int_0^c(tb_t-J_t)\cdot\dif b_t\\
 &=b_c\cdot A_c-\int_0^c b_t\cdot\dif A_t\\
 &=\int_0^c b_t\cdot(b_c-b_t)\,\dif t .
\end{align*}
Substitution proves \eqref{eq:terminal}.
\end{proof}

\section{A defective logarithmic Sobolev inequality on loops}\label{sec:entropy}

The identities in Lemma~\ref{lem:two} hold under Wiener measure.
We first approximate the bridge measure on each $\Fr_s$, $s<1$,
by densities depending on $X_c$ with $s<c<1$. We then apply both
identities to the same density. The difference of the two directions
extends to an element of $\mathbb H$, so the resulting derivative
can be estimated by the loop energy.
\begin{proposition}\label{prop:entropy}

There exist $A,B_0\ge0$ depending only on $d,T$ such that
$$
 \Ent_\mu(F^2)\le A\cE_\mu(F)+B_0\|F\|_2^2,
 \qquad F\in\DD_\mu .
$$
\end{proposition}

We first prove the estimate for $F\in\mathcal C$ with $\|F\|_2=1$.
Unless otherwise indicated, $C$ denotes a positive constant depending
only on $d,T$ and may vary from line to line.

\subsection{Endpoint weights and comparison estimates}

Let $\bar\sigma:=\sigma(S^d)^{-1}\sigma$ be the normalized
Riemannian volume measure on $(S^d,\widehat g)$ and let
$$
 P_{\bar\sigma}(\cdot)
 :=\int_{S^d}P_x(\cdot)\,\dif\bar\sigma(x)
$$
be the law of Brownian motion with initial distribution
$\bar\sigma$. Denote by $\E_{\bar\sigma}$ the corresponding
expectation.

\begin{lemma}\label{lem:uniform}
Under $P_{\bar\sigma}$, for each fixed $0<t\le1$, $X_t$ has law
$\bar\sigma$ and is independent of $|b_t|$.
\end{lemma}

\begin{proof}
Choose a measurable initial frame $U_0(x)$ at each $x\in S^d$.
Replacing $U_0(x)$ by $U_0(x)K$, $K\in O(d)$, replaces $(U,b)$ by
$(UK,K^\top b)$ and leaves $(X_t,|b_t|)$ unchanged.
For $O\in SO(d+1)$, the pair $(OX,OU)$ solves the frame equations
with initial frame $OU_0(x)$ at $Ox$ and driver $b$. Since
$OU_0(x)$ and $U_0(Ox)$ differ by an orthogonal matrix, we have
$$
 \E_{Ox}[\mathbf1_A(X_t)f(|b_t|)]
 =\E_x[\mathbf1_A(OX_t)f(|b_t|)]
$$
for every Borel set $A$ and every bounded Borel function $f\ge0$.
Integrating over $x$ and using rotation invariance of $\bar\sigma$, we obtain
\begin{align*}
 \nu_f(A)&:=\E_{\bar\sigma}[\mathbf1_A(X_t)f(|b_t|)]\\
 &=\E_{\bar\sigma}[\mathbf1_{O^{-1}A}(X_t)f(|b_t|)]
 =\nu_f(O^{-1}A).
\end{align*}
By uniqueness of the rotation invariant probability measure on $S^d$,
$$
 \nu_f(A)=\bar\sigma(A)\nu_f(S^d)
 =\bar\sigma(A)\E_{\bar\sigma}[f(|b_t|)] .
$$
Taking $f=1$ gives the marginal law, and taking $f=\mathbf1_D$
for Borel $D\subset[0,\infty)$ gives independence.
\end{proof}

\begin{lemma}\label{lem:exp}
For every $\alpha\in(0,1)$ there exist $c_0\in(0,1)$ and $C_\alpha<\infty$,
depending only on $d,T,\alpha$, such that for $c_0<c<1$
and every nonnegative $k\in L^1(S^d,\sigma)$,
\begin{equation}\label{eq:exp}
 \E_x\big[k(X_c)\exp(\alpha|b_c|^2/2)\big]
 \le C_\alpha\int_{S^d}k\,\dif\sigma
\end{equation}
uniformly in $x\in S^d$.
\end{lemma}

\begin{proof}
Choose $0<r<1$ so close to one that
$\gamma=\alpha(\sqrt r+\sqrt{1-r})^2<1$, and take
$c_0=(1+r)/2$. For $c_0<c<1$,
\begin{align*}
 |b_c|&\le |b_r|+|b_c-b_r|\\
 &=\sqrt r\,\frac{|b_r|}{\sqrt r}
    +\sqrt{c-r}\,\frac{|b_c-b_r|}{\sqrt{c-r}}\\
 &\le(\sqrt r+\sqrt{c-r})
 \max\left\{\frac{|b_r|}{\sqrt r},
             \frac{|b_c-b_r|}{\sqrt{c-r}}\right\}.
\end{align*}
Since $\alpha(\sqrt r+\sqrt{c-r})^2\le\gamma$,
$$
 e^{\alpha|b_c|^2/2}\le
 e^{\gamma|b_r|^2/(2r)}+e^{\gamma|b_c-b_r|^2/(2(c-r))}.
$$
By the Markov property of $X$ and the
$\Fr_r$-measurability of $b_r$, we have
\begin{align*}
 &\E_x\big[k(X_c)e^{\gamma|b_r|^2/(2r)}\big]\\
 &=\E_x\left[e^{\gamma|b_r|^2/(2r)}
       \E_x[k(X_c)\mid\Fr_r]\right]\\
 &=\E_x\left[e^{\gamma|b_r|^2/(2r)}
       \int_{S^d}p_{c-r}(X_r,y)k(y)\,\dif\sigma(y)\right]\\
 &\le \|p_{c-r}\|_\infty
       \E_x\big[e^{\gamma|b_r|^2/(2r)}\big]
       \int_{S^d}k\,\dif\sigma\\
 &=(1-\gamma)^{-d/2}\|p_{c-r}\|_\infty
       \int_{S^d}k\,\dif\sigma,
\end{align*}
where the last equality follows from
$b_r/\sqrt r\sim N(0,I_d)$.

For the second term, let $\ell=c-r$ and set
$$
 \widetilde b_t=b_{r+t}-b_r,\qquad 0\le t\le\ell .
$$
The process $\widetilde b$ is Brownian and independent of $\Fr_r$.
On $[r,c]$ the frame system restarts at $(X_r,U_r)$ with driver
$\widetilde b$. By strong uniqueness its conditional law is determined
by these initial data. As in Lemma~\ref{lem:uniform}, changing the
initial frame rotates the anti-development without changing its norm.
Thus the conditional expectation below depends only on $X_r$, and
\begin{align*}
 &\E_x\left[
 k(X_c)e^{\gamma|b_c-b_r|^2/(2\ell)}
 \,\middle|\,\Fr_r\right]\\
 &=\E_x\left[
 k(X_{r+\ell})e^{\gamma|\widetilde b_\ell|^2/(2\ell)}
 \,\middle|\,\Fr_r\right]\\
 &=\left.\E_y\left[
 k(X_\ell)e^{\gamma|b_\ell|^2/(2\ell)}
 \right]\right|_{y=X_r}.
\end{align*}
Consequently,
\begin{align*}
 &\E_x\big[k(X_c)e^{\gamma|b_c-b_r|^2/(2\ell)}\big]\\
 &=\int_{S^d}p_r(x,y)
   \E_y\big[k(X_\ell)e^{\gamma|b_\ell|^2/(2\ell)}\big]
   \,\dif\sigma(y)\\
 &\le \|p_r\|_\infty\,\sigma(S^d)
   \E_{\bar\sigma}\big[
   k(X_\ell)e^{\gamma|b_\ell|^2/(2\ell)}\big]\\
 &=\|p_r\|_\infty\,\sigma(S^d)
   \E_{\bar\sigma}[k(X_\ell)]
   \E_{\bar\sigma}\big[e^{\gamma|b_\ell|^2/(2\ell)}\big]\\
 &=(1-\gamma)^{-d/2}\|p_r\|_\infty
   \int_{S^d}k\,\dif\sigma,
\end{align*}
where we have used Lemma~\ref{lem:uniform} and the fact
that $b_\ell/\sqrt\ell\sim N(0,I_d)$.
Since $(1-r)/2<c-r<1-r$, adding the two bounds gives
\eqref{eq:exp} with
$$
 C_\alpha=(1-\gamma)^{-d/2}
 \left(\|p_r\|_\infty+
 \sup_{(1-r)/2\le t\le 1-r}\|p_t\|_\infty\right)<\infty .
$$
\end{proof}

We next choose an endpoint weight whose normalized powers approximate
the bridge measure on each $\Fr_s$, $s<1$. For $0<c<1$ put $u=1-c$ and set
$$
 \rho(z)=\frac{|z-o|_{\mathbb R^{d+1}}^2}{T}=\frac{2(1-z\cdot o)}{T},
 \qquad V_u(z)=(1+\rho(z)/u)^{-d},\qquad V=V_u(X_c).
$$

\begin{lemma}\label{lem:approx}
For $j=1,2$ set $I_j=I_j(u)=\int_{S^d}V_u^j\,\dif\sigma$.
There exists a constant $C=C(d,T)>0$ such that, for all sufficiently small $u>0$,
\begin{equation}\label{eq:mass}
 C^{-1}u^{d/2}\le I_j\le Cu^{d/2},\quad j=1,2.
\end{equation}
For every $0\le s<1$ and $Y\in L^\infty(\Fr_s,P)$,
$$
 \lim_{c\uparrow1}\frac{\E_P[YV^j]}{I_j}=p_1(o,o)\E_\mu[Y].
$$
\end{lemma}

\begin{proof}
Let $r_0=\pi/(2\sqrt T)$. In normal coordinates
$z=\exp_o(\sqrt u\,y)$, $|y|<r_0/\sqrt u$, we have
$$
 \rho(z)=\frac4T\sin^2\frac{\sqrt{Tu}|y|}{2},
 \qquad
 \dif\sigma(z)=u^{d/2}
 \left(\frac{\sin(\sqrt{Tu}|y|)}
 {\sqrt{Tu}|y|}\right)^{d-1}\dif y.
$$
Since $2r/\pi\le\sin r\le r$ for $0\le r\le\pi/2$,
$$
 \frac4{\pi^2}u|y|^2\le\rho(z)\le u|y|^2,
 \qquad
 \left(\frac2\pi\right)^{d-1}u^{d/2}\dif y
 \le\dif\sigma(z)\le u^{d/2}\dif y.
$$
Hence, for $0<u<r_0^2$ and $j=1,2$,
\begin{align*}
 &2^{-2d}\left(\frac2\pi\right)^{d-1}
 u^{d/2}\int_{|y|\le1}\dif y\\
 &\qquad\le
 \int_{B_{\widehat g}(o,r_0)}V_u(z)^j\,\dif\sigma(z)\\
 &\qquad\le u^{d/2}\int_{\mathbb R^d}
 \left(1+\frac4{\pi^2}|y|^2\right)^{-d}\dif y.
\end{align*}
For every open neighbourhood $A\subsetneq S^d$ of $o$,
$\inf_{S^d\setminus A}\rho>0$. Thus
$$
 \int_{S^d\setminus A}V_u(z)^j\,\dif\sigma(z)
 \le \sigma(S^d)
 \left(1+\frac{\inf_{S^d\setminus A}\rho}{u}\right)^{-dj}
 =O(u^{dj})=o(u^{d/2}).
$$
Taking $A=B_{\widehat g}(o,r_0)$ gives \eqref{eq:mass}.
Dividing by $I_j$ for arbitrary such $A$, we obtain
$$
 I_j^{-1}V_u^j\,\dif\sigma
 \longrightarrow\delta_o
 \quad\hbox{weakly as }u\downarrow0.
$$

Fix $s<1$ and $Y\in L^\infty(\Fr_s,P)$. For $s<c<1$ the Markov
property gives
\begin{align*}
 \frac{\E_P[YV^j]}{I_j}
 &=\frac1{I_j}\E_P\big[Y\,\E_P[V_u^j(X_c)\mid\Fr_s]\big]\\
 &=\int_{S^d}f_c(z)\frac{V_u(z)^j}{I_j}\,\dif\sigma(z),
 \qquad f_c(z)=\E_P[Yp_{c-s}(X_s,z)] .
\end{align*}
Since $1-s>0$, $f_1$ is continuous and
$\|f_c-f_1\|_\infty\le\|Y\|_\infty\|p_{c-s}-p_{1-s}\|_\infty\to0$.
By weak convergence and \eqref{eq:bridge},
$$
 \lim_{c\uparrow1}\frac{\E_P[YV^j]}{I_j}
 =f_1(o)=\E_P[Yp_{1-s}(X_s,o)]=p_1(o,o)\E_\mu[Y].
$$
\end{proof}

We now compare entropy and energy under the weighted and pinned
measures. Fix $F=f(X_{t_1},\ldots,X_{t_n})\in\mathcal C$ with
$0<t_1<\cdots<t_n=s<1$ and $\E_\mu[F^2]=1$. On the free path space
we use the same cylinder expression. For $s<c<1$ define
$$
G=1+F^2,\qquad m=\E_P[GV^2],\qquad
 \frac{\dif Q}{\dif P}=R=\frac{GV^2}{m}.
$$
Then $\E_\mu G=2$, $R\in\mathcal C$ and $0<\min R\le\max R<\infty$.
Put
$$
 H=\Ent_P R-\tfrac d2\log(1/u),\qquad
 \Ent_P R=\E_Q[\log R],\qquad B=\E_Q[|b_c|^2].
$$

\begin{lemma}\label{lem:compare}
For every $\alpha\in(0,1)$ there exists $C=C(d,T,\alpha)$ such that,
for each $F$ as above, there is a $c_*\in(\max\{s,c_0(\alpha)\},1)$
for which the following estimates hold whenever $c_*<c<1$:
\begin{equation}\label{eq:compare}
 \begin{aligned}
 \max\{\Ent_\mu(F^2),\alpha B\}&\le 2H+C,\\
 \E_Q\big[\|D\log R\|_{\mathbb H}^2\big]&\le C(1+\cE_\mu(F)).
 \end{aligned}
\end{equation}

\end{lemma}

\begin{proof}
Since $\E_\mu[G]=2$, Lemma~\ref{lem:approx} gives
$$
 \lim_{c\uparrow1}\frac{\E_P[GV^j]}{I_j}=2p_1(o,o),\qquad j=1,2 .
$$
Thus there exists $c_1=c_1(F)\in(s,1)$ such that for $c>c_1$
both ratios lie between $p_1(o,o)$ and $3p_1(o,o)$.
By \eqref{eq:mass} and $0<V\le1$, increasing $c_1$ if necessary, we have
\begin{equation}\label{eq:mass-G}
 C^{-1}u^{d/2}\le m=\E_P[GV^2]\le\E_P[GV]\le Cu^{d/2}.
\end{equation}

\noindent\textit{(i) Entropy estimate.}
Let $Y>0$ satisfy $\E_P[VY]<\infty$ and $\log Y\in L^1(Q)$.
By Jensen's inequality and $\dif Q=R\,\dif P$,
\begin{align*}
 \E_Q[\log Y]-\Ent_P R
 &=\E_Q\left[\log\frac{VY}{R}\right]+\E_Q\left[\log\frac1V\right]\\
 &\le\log\E_Q\left[\frac{VY}{R}\right]+\log\E_Q\left[\frac1V\right]\\
 &=\log\E_P[VY]+\log\frac{\E_P[GV]}m .
\end{align*}
Thus \eqref{eq:mass-G} and the definition of $H$ yield
\begin{equation}\label{eq:aux-H}
 \E_Q[\log Y]\le H+\log\big(u^{-d/2}\E_P[VY]\big)+C .
\end{equation}
Taking $Y=G$ and using \eqref{eq:mass-G} gives $\E_Q[\log G]\le H+C$.
On the other hand, Lemma~\ref{lem:approx} implies
\begin{align*}
 \lim_{c\uparrow1}\E_Q[\log G]
 &=\lim_{c\uparrow1}\frac{\E_P[V^2G\log G]/I_2}{\E_P[V^2G]/I_2}\\
 &=\tfrac12\E_\mu[G\log G]\ge\tfrac12\Ent_\mu(F^2),
\end{align*}
since $(1+x)\log(1+x)\ge x\log x$ for $x\ge0$ and $\E_\mu[F^2]=1$.
Hence $\tfrac12\Ent_\mu(F^2)\le\E_Q[\log G]+1\le H+C$
for all $c$ sufficiently close to $1$.

For $c>c_0(\alpha)$, \eqref{eq:exp} with $k=V_u$ and \eqref{eq:mass} give
$$
 \E_P[Ve^{\alpha|b_c|^2/2}]\le C_\alpha I_1\le C_\alpha' u^{d/2}.
$$
Since $R$ is bounded for fixed $F,c$, we have $B<\infty$.
Taking $Y=e^{\alpha|b_c|^2/2}$ in \eqref{eq:aux-H} now gives
$\alpha B/2\le H+C(d,T,\alpha)$. This proves the first inequality
in \eqref{eq:compare}.

\noindent\textit{(ii) Gradient estimate.}
Since $D\log R=2F DF/G+D\log V^2$, we have
\begin{align*}
 \E_Q\|D\log R\|_{\mathbb H}^2
 &\le8\E_Q\left[\frac{F^2}{G^2}\|DF\|_{\mathbb H}^2\right]
 +2\E_Q\|D\log V^2\|_{\mathbb H}^2\\
 &\le\frac8m\E_P[V^2\|DF\|_{\mathbb H}^2]
 +2\E_Q\|D\log V^2\|_{\mathbb H}^2 ,
\end{align*}
where the second inequality follows from $F^2/G\le1$.
By \eqref{eq:green} and compactness, $\|DF\|_{\mathbb H}^2\in L^\infty(\Fr_s,P)$.
Lemma~\ref{lem:approx} therefore gives
\begin{equation}\label{eq:energy-limit}
 \lim_{c\uparrow1}\frac{\E_P[V^2\|DF\|_{\mathbb H}^2]}m
 =\frac{\E_\mu\|DF\|_{\mathbb H}^2}{\E_\mu[G]}=\tfrac12\cE_\mu(F).
\end{equation}
For the endpoint term, $\nabla\rho(z)=-2(o-(z\cdot o)z)$ implies
$|\nabla\rho|_{\widehat g}^2=4\rho-T\rho^2$. Hence
$$
 u|\nabla\log V_u^2|_{\widehat g}^2
 =\frac{4d^2u|\nabla\rho|_{\widehat g}^2}{(u+\rho)^2}
 \le\frac{16d^2u\rho}{(u+\rho)^2}\le4d^2 .
$$
Since $V$ depends only on $X_c$, its contribution in \eqref{eq:green}
contains the factor $c-c^2=cu$. Consequently,
$$
 \|D\log V^2\|_{\mathbb H}^2
 =cu|\nabla\log V_u^2(X_c)|_{\widehat g}^2\le4d^2 .
$$
By \eqref{eq:energy-limit}, increasing the lower bound on $c$ if necessary,
we obtain
\begin{align*}
 \E_Q\|D\log R\|_{\mathbb H}^2
 &\le 8\left(\tfrac12\cE_\mu(F)+1\right)+8d^2 .
\end{align*}
Choosing $c_*<1$ so that (i) and (ii) hold for every $c>c_*$
gives \eqref{eq:compare} with $C$ independent of $F$ and $c$.
\end{proof}

\subsection{An energy identity under the weighted measure}\label{sec:bridge-energy}

To estimate $H$ in \eqref{eq:compare}, let $L_t=\E_P[R\mid\Fr_t]$
and let $\xi$ be the integrand in \eqref{eq:martingale} for $\Psi=R$.
Since $\Fr_0$ is $P$-trivial and $R$ is $\Fr_c$-measurable,
$$
 L_0=\E_P[R]=\frac{\E_P[GV^2]}{m}=1,\qquad L_c=R .
$$
For fixed $F,c$, we have $0<\min R\le L_t\le\max R$.
By \eqref{eq:xi-bound}, $v_t=\xi_t/L_t$ is bounded and predictable. Thus
$$
 \dif L_t=L_tv_t\cdot\dif b_t,\qquad
 L_t=\exp\left(\int_0^t v_s\cdot\dif b_s-\frac12\int_0^t|v_s|^2\,\dif s\right).
$$
Since $\dif Q=L_c\,\dif P$, Girsanov's theorem implies that
$b_t^Q=b_t-\int_0^t v_s\,\dif s$ is Brownian under $Q$ on $[0,c]$.
Substituting $\dif b_t=\dif b_t^Q+v_t\,\dif t$ into $\log L_c$ gives
$$
 \log R=\int_0^c v_t\cdot\dif b_t^Q+\frac12\int_0^c|v_t|^2\,\dif t .
$$
The stochastic integral has zero $Q$-expectation since $v$ is bounded.
Using $\E_Q[\log R]=\Ent_P R$, we obtain
\begin{equation}\label{eq:follmer}
 2\Ent_P R=\E_Q\int_0^c|v_t|^2\,\dif t .
\end{equation}
Similarly, $\sup_{t\le c}\E_Q|b_t|^2\le dc\max R$.
Taking $Q$-expectations in
$$
 \dif|b_t|^2=2b_t\cdot\dif b_t^Q+(2b_t\cdot v_t+d)\,\dif t
$$
gives
\begin{equation}\label{eq:bv}
 2\E_Q\int_0^c b_t\cdot v_t\,\dif t=B-cd .
\end{equation}

To pair the drift with a loop direction, subtract a Euclidean bridge
driven by $b^Q$. For $0\le t\le c$ write $u_t=1-t$ and set
\begin{equation}\label{eq:wbridge}
 Z_t=u_t\int_0^t\frac{\dif b_s^Q}{u_s},\qquad a_t=b_t-Z_t .
\end{equation}
Put
\begin{equation}\label{eq:direction}
 h_t=\begin{cases}
 a_t-tb_c,&0\le t\le c,\\
 (1-t)(u b_c-Z_c)/u,&c<t\le1 .
 \end{cases}
\end{equation}
The second branch is the affine continuation from $h_c$ to zero.
Set $N=\E_Q\|h\|_{\mathbb H}^2$, with the norm interpreted as $+\infty$
outside $\mathbb H$.

\begin{lemma}\label{lem:bridge}
The process $a$ is absolutely continuous with predictable derivative
$\dot a_t=v_t+Z_t/u_t$ in $L^2(P\otimes\dif t)\cap L^2(Q\otimes\dif t)$.
Moreover, $h\in L^2(Q;\mathbb H)$ and
\begin{equation}\label{eq:square}
 2\E_Q\int_0^c\dot a_t\cdot v_t\,\dif t=N+B+2H .
\end{equation}
\end{lemma}

\begin{proof}
By It\^o's isometry under $Q$ and \eqref{eq:wbridge},
$$
 \E_Q|Z_t|^2=d\,u_t^2\int_0^t\frac{\dif s}{u_s^2}
 =d\,t(1-t),\qquad 0\le t\le c .
$$
Differentiating \eqref{eq:wbridge} gives
$$
 \dif Z_t=\dif b_t^Q-\frac{Z_t}{u_t}\,\dif t,\qquad
 \dif a_t=\left(v_t+\frac{Z_t}{u_t}\right)\dif t .
$$
Since $Z$ is adapted and continuous, $\dot a$ is predictable.
By \eqref{eq:follmer} and the second moment of $Z_t$,
\begin{align*}
 \E_Q\int_0^c|\dot a_t|^2\,\dif t
 &\le 2\E_Q\int_0^c|v_t|^2\,\dif t
      +2\int_0^c\frac{\E_Q|Z_t|^2}{u_t^2}\,\dif t\\
 &=4\Ent_P R+2d\int_0^c\frac{t}{1-t}\,\dif t<\infty .
\end{align*}
Since $\dif Q=R\,\dif P$ and $\min R>0$, we also have
$\dot a\in L^2(P\otimes\dif t)$.

Since $a_c-cb_c=u b_c-Z_c$, the two branches in \eqref{eq:direction}
agree at $c$. Hence $h$ is absolutely continuous with $h_0=h_1=0$ and
$$
 \dot h_t=\begin{cases}
   \dot a_t-b_c,&0<t<c,\\
   -b_c+Z_c/u,&c<t<1
 \end{cases}
 \qquad\text{for a.e. }t.
$$
In particular, $h\in\mathbb H$ almost surely. Using $a_c=b_c-Z_c$ and $c+u=1$ gives
\begin{align*}
 \|h\|_{\mathbb H}^2
 &=\int_0^c|\dot a_t-b_c|^2\,\dif t+\frac{|u b_c-Z_c|^2}{u}\\
 &=\int_0^c|\dot a_t|^2\,\dif t-2(a_c+Z_c)\cdot b_c
   +(c+u)|b_c|^2+\frac{|Z_c|^2}{u}\\
 &=\int_0^c|\dot a_t|^2\,\dif t-|b_c|^2+\frac{|Z_c|^2}{u}.
\end{align*}
Taking expectations gives $N<\infty$. Since $\dot a_t-v_t=Z_t/u_t$,
\begin{align*}
 \frac{\E_Q|Z_c|^2}{u}+\E_Q\int_0^c|\dot a_t-v_t|^2\,\dif t
 &=cd+d\int_0^c\frac{t}{1-t}\,\dif t\\
 &=d\log(1/u).
\end{align*}
Expanding the square and using the expression for $N$ together with
\eqref{eq:follmer}, we obtain
$$
 d\log(1/u)=N+B+2\Ent_P R-2\E_Q\int_0^c\dot a_t\cdot v_t\,\dif t .
$$
Since $2H=2\Ent_P R-d\log(1/u)$, this gives \eqref{eq:square}.
\end{proof}

\subsection{Proof of Proposition~\ref{prop:entropy}}\label{sec:prop-proof}

Fix $F\in\mathcal C$ with $\E_\mu[F^2]=1$. Set
\begin{equation}\label{eq:parameters}
 q=\max\{1-\lambda/2,0\},\qquad \alpha=(1+q)/2 .
\end{equation}
Since $\lambda>0$, we have $q<\alpha<1$.
For this $\alpha$ and the given $F$, choose any $c\in(c_*,1)$
as in Lemma~\ref{lem:compare}. All constants below are independent
of this choice and of $F$.

Since $R$ depends only on observations up to $c$ and
$h=a-\eta$ on $[0,c]$ by \eqref{eq:direction},
$$
 \E_P[D_hR]=\E_P[D_aR]-\E_P[D_\eta R].
$$
By Lemma~\ref{lem:bridge}, $a$ satisfies the hypotheses of \eqref{eq:free}.
Put $K_t=(\dot a_t+\lambda a_t)\cdot v_t$. Since $K_t$ is $\Fr_t$-measurable
for almost every $t$, $\E_P[L_tK_t]=\E_P[RK_t]=\E_Q[K_t]$.
Boundedness of $R,v$ and square integrability of $\dot a$ justify Fubini's
theorem. Hence, by $\xi_t=L_tv_t$,
\begin{align*}
 \E_P[D_a R]
 &=\E_P\int_0^c(\dot a_t+\lambda a_t)\cdot L_tv_t\,\dif t\\
 &=\E_Q\int_0^c(\dot a_t+\lambda a_t)\cdot v_t\,\dif t .
\end{align*}
Substituting $a_t=b_t-Z_t$ and applying \eqref{eq:square} and
\eqref{eq:bv} to the first two terms gives
\begin{align*}
 \E_P[D_a R]
 &=\E_Q\int_0^c\dot a_t\cdot v_t\,\dif t
   +\lambda\E_Q\int_0^c b_t\cdot v_t\,\dif t
   -\lambda\E_Q\int_0^c Z_t\cdot v_t\,\dif t\\
 &=\tfrac12(N+B)+H+\tfrac\lambda2(B-cd)
   -\lambda\E_Q\int_0^c Z_t\cdot v_t\,\dif t .
\end{align*}
By Lemma~\ref{lem:bridge}, $v_t=\dot h_t+b_c-Z_t/u_t$ for
a.e.\ $t<c$ and $\E_Q[|Z_t|^2]=d\,t(1-t)\le d/4$. Hence
\begin{align*}
 \E_Q\int_0^c Z_t\cdot v_t\,\dif t
 &=\E_Q\int_0^c Z_t\cdot(\dot h_t+b_c)\,\dif t
      -\E_Q\int_0^c\frac{|Z_t|^2}{u_t}\,\dif t\\
 &\le\left(\E_Q\int_0^c|Z_t|^2\,\dif t\right)^{1/2}
          \big(\sqrt N+\sqrt{cB}\big)\\
 &\le\tfrac{\sqrt d}{2}\,(\sqrt N+\sqrt B).
\end{align*}
By \eqref{eq:terminal} with $\Psi=R$,
\begin{align*}
 \E_P[D_\eta R]
 &=B-cd+\lambda\E_Q\int_0^c b_t\cdot(b_c-b_t)\,\dif t\\
 &=B-cd+\lambda \E_Q\int_0^c
       \left(\frac{|b_c|^2}4-|b_t-b_c/2|^2\right)\,\dif t\\
 &\le B-cd+\lambda cB/4 .
\end{align*}

Since $D_aR=D_hR+D_\eta R$, the identity for $\E_P[D_aR]$ gives
\begin{align*}
 2H+N&=2\E_P[D_hR]+2\E_P[D_\eta R]-(1+\lambda)B+\lambda cd\\
 &\quad+2\lambda\E_Q\int_0^c Z_t\cdot v_t\,\dif t .
\end{align*}
Substituting the preceding two upper bounds, we obtain
\begin{align*}
 2H+N
 &\le 2\E_P[D_hR]+(1-\lambda+\lambda c/2)B\\
 &\quad+(\lambda-2)cd+C(\sqrt N+\sqrt B).
\end{align*}
By the chain rule, the Cauchy--Schwarz inequality and \eqref{eq:compare},
\begin{align*}
 |\E_P[D_hR]|
 &=\big|\E_Q[\langle D\log R,h\rangle_{\mathbb H}]\big|\\
 &\le\big(\E_Q\|D\log R\|_{\mathbb H}^2\big)^{1/2}\sqrt N
 \le C\sqrt{(1+\cE_\mu(F))N}.
\end{align*}
Since $1-\lambda+\lambda c/2\le q$ by \eqref{eq:parameters}, we obtain
\begin{equation}\label{eq:retain}
 2H+N\le qB+C\big(1+\sqrt{(1+\cE_\mu(F))N}+\sqrt B\big).
\end{equation}

Combining $\alpha B\le2H+C$ with \eqref{eq:retain} and applying
Young's inequality, we obtain
\begin{align*}
 (\alpha-q)B+N
 &\le C\big(1+\sqrt{(1+\cE_\mu(F))N}+\sqrt B\big)\\
 &\le \tfrac12(\alpha-q)B+\tfrac12 N+C(1+\cE_\mu(F)).
\end{align*}
As $\alpha-q>0$, it follows that $B+N\le C(1+\cE_\mu(F))$.
Substituting into \eqref{eq:retain} and using \eqref{eq:compare}, we obtain
$$
 \Ent_\mu(F^2)\le 2H+C\le C(1+\cE_\mu(F)).
$$
Thus the estimate holds for normalized cylinders, with constants
depending only on $d,T$. By homogeneity,
$$
 \Ent_\mu(F^2)\le A\cE_\mu(F)+B_0\|F\|_2^2,
 \qquad F\in\mathcal C .
$$
For $F\in\DD_\mu$, choose $F_n\in\mathcal C$ converging to $F$
in the graph norm. Passing to a subsequence, we may assume that
$F_n\to F$ $\mu$-a.s. Since $x\log x\ge-1/e$ for $x\ge0$ and
$\|F_n\|_2^2\to\|F\|_2^2$, Fatou's lemma gives
\begin{align*}
 \Ent_\mu(F^2)
 &\le\liminf_{n\to\infty}\Ent_\mu(F_n^2)\\
 &\le\lim_{n\to\infty}\big(A\cE_\mu(F_n)+B_0\|F_n\|_2^2\big)
 = A\cE_\mu(F)+B_0\|F\|_2^2 .
\end{align*}
This proves Proposition~\ref{prop:entropy}.\qed

\subsection{Proof of Theorem~\ref{thm:loop}}\label{sec:main-proof}

Theorem~\ref{thm:loop} follows
by combining the defective LSI of Proposition~\ref{prop:entropy} with
the weak PI of Chen, Li and Wu \cite[Theorem~5.1]{CLW} on
$(S^d,\widehat g)$, as in Wang
\cite[Theorems~3.3.1 and~5.1.8, Proposition~4.1.2(2)]{WangBook}.\qed

\clearpage
\pdfbookmark[1]{References}{references}

\end{document}